\documentclass[11pt]{amsart}
\usepackage{amssymb}
\usepackage{amsfonts}
\usepackage{amsmath}
\usepackage[utf8]{inputenc}
\usepackage[mathscr]{eucal}
\usepackage{xypic}
\usepackage{graphicx}
\usepackage[english]{babel}
\usepackage{epsfig}
\usepackage{mathrsfs}
\usepackage[all]{xy}
\usepackage{tikz}
\usetikzlibrary{matrix, arrows, plotmarks}
\usepackage{pgfplots}
\def\g{{\rm{g}}}

\newtheorem{theorem}{Theorem}

\newtheorem{corollary}[theorem]{Corollary}
\newtheorem{lemma}[theorem]{Lemma}
\newtheorem{proposition}[theorem]{Proposition}
\theoremstyle{definition}

\newtheorem{definition}[theorem]{Definition}
\newtheorem{example}[theorem]{Example}
\newtheorem{remark}[theorem]{Remark}
\newtheorem{algorithm}[theorem]{Algorithm}

\def\mod{\textrm{mod}\ }
\def\max{{\rm max}}
\def\min{{\rm min}}
\def\msg{{\rm msg}}

\def\Ap{{\rm{Ap}}}
\def\m{{\rm{m}}}

\def\e{{\rm{e}}}
\def\g{{\rm{g}}}
\def\q{{\rm{q}}}

\def\F{{\rm{F}}}

\def\card {{\rm card}}
\def\N{{\mathbb N}}
\def\Z{{\mathbb Z}}
\def\Q{{\mathbb Q}}
\def\F{{\rm F}}

\def\l{{\rm l}}
\def\n{{\rm n}}
\def\mgs{{\rm msg}}

\begin{document}

\title[Almost-Positioned  numerical semigroups]{Almost-Positioned  numerical semigroups}

\author{M.B. Branco}
\address{Departamento de Matemática, Universidade de Évora, 7000 Évora, Portugal}
\email{mbb@uevora.pt}

\author{M.C. Faria}
\address{Área Departamental de Física, Instituto Sup. Eng. de Lisboa, 1959-007 Lisboa, Portugal}
\email{mfaria@adf.isel.ipl.pt }

\author{J.C. Rosales}
\address{Departamento de Álgebra, Universidad de Granada, E-18071 Granada, Spain}
\email{jrosales@ugr.es}

\thanks{The first author is supported by the project FCT PTDC/MAT/73544/2006. The third autor was partially supported by the research groups FQM-343 (Junta de Andalucia/Feder) and by the project  MTM2017-84890-P. 2010 Mathematics Subject Classification: 20M14, 11D07.}

\begin{abstract}
A numerical semigroup S is almost-positioned if for all $s\in \N\backslash S$ we have that $\F(S)+\m(S)+1-s\in S$. In this note
we give algorithmics for computing the whole set of almost-positioned numerical semigroup  with fixed multiplicity and Frobenius number. Moreover, we prove Wilf's conjecture for this type of numerical semigroups.
\end{abstract}


\maketitle

\section{Introduction}\label{S1}
In this section we fix notation and recall the basic definitions and concepts which will be used as well as a brief structure of this note.

Let $\Z$ be the set of integers and $\N=\left\{z\in \Z ~|~z\geq 0\right\}$.  A submonoid of $(\N,+)$ is a subset $M$ of $\N$ closed under addition, containing the zero element.  A submonoid $S$ of $(\N,+)$ such that $\N\backslash S$ is finite is called a numerical semigroup.

If $S$ is a numerical semigroup, then $\m(S)=\min (S \backslash \{0\})$, $\F(S)=\max \left\{z\in \Z ~|~ z\not\in S\right\}$ and 
$\g(S)=\card (\N\backslash S)$ (cardinality  of $\N\backslash S$) are  three important invariants called multiplicity, Frobenius number and genus of $S$, respectively.

Let $k$ be a positive integer. A numerical semigroup $S$ is $k$-positioned if for all $x\in\N\backslash S$ 
we have that $k-x\in S$. It is clear that if $S$ is  a $k$-positioned numerical semigroup  then $k\geq \F(S)$. 
Symmetric numerical semigroups are $\F(S)$-positioned  which were introduced in  \cite{kunz} and have been widely studied (see for example \cite{j.algebra} and  \cite{barucci}).

If  $S$ is a $k$-positioned numerical semigroup and not symmmetric then $k\geq \F(S)+\m(S)$. Using the terminology introduced in \cite{posicionados} $S$ is called a positioned numerical semigroup if it is $\F(S)+\m(S)$-positioned.

\begin{definition}\label{d1}
A numerical semigroup $S$ is an almost-positioned  numerical semigroup (AP-semigroup, for short) if $S$ is $\F(S)+\m(S)+1$-positioned.
\end{definition}

In this note we are interested to study this kind of numerical semigroups.

Following the terminology introduced in \cite{elementares} $S$ is an elementary numerical semigroup if $\F(S)<2m(S)$. In Section $2$, we study the elementary almost-positioned  numerical semigroups. Particularly, we get an algorithm for computing the whole set of elementary almost-positioned numerical semigroups  with a given multiplicity $m$ and Frobenius number $\F$.

Given a nonempty subset $\mathcal X$ of $\N$ we will denote by $\left\langle \mathcal X\right\rangle$ the smallest submonoid of $\left(\N,+ \right)$ containing $\mathcal X$, that is,
\[\left\langle \mathcal X\right\rangle := \left\{\sum_{i=1}^{n}\lambda_ix_i ~|~ n\in\N\backslash\{0\}, x_i\in \mathcal X, \lambda_i\in\N ~\text{for all}~ i\in\left\{1,\ldots ,n\right\} \right\}.\]
It is well known (see for instance \cite{libro}) that $\left\langle \mathcal X\right\rangle$ is a numerical semigroup if and only if $\gcd\left(\mathcal X\right)=1$.

In Section $3$,  we study the non elementary almost-positioned  numerical semigroups. Observe that in this case we have that $\F(S)> 2\m(S)$ and $\m(S)+1\in S$.

Now, following the terminology introduced in \cite{pacific} a numerical semigroup is irreducible if it cannot be expressed as the intersection of two numerical semigroups properly containing it. In Section $3$, we prove that if $S$ is an irreducible numerical semigroup and $\m(S)+1\in S$, then $S$ is an almost-positioned  numerical semigroup. 
Let  $\mathscr A(m, F)$ be the set of all almost-positioned numerical semigroups  with  multiplicity $m$ and Frobenius number $F$ and 
\begin{multline*}
\mathscr I(\left\langle m,m+1\right\rangle, F):=\left\{S~|~ S ~ \text{ is irreducible numerical semigroup},  \right.\\ \left. \m(S)=m, \F(S)=F \text{and}~ \m(S)+1\in S \right\}.
 \end{multline*}
In Section $3$, we define an equivalence relation $\sim$ over $\mathscr A(m, F)$: $S \sim T$ if and only if 
$S\cup \left\{x\in \N\backslash S ~|~ F-x\not\in S ~\text{and} ~x>\frac{F}{2}\right\}$=$T\cup \left\{x\in \N\backslash T ~|~ F-x\not\in T ~\text{and} ~x>\frac{F}{2}\right\}$.  We show that
 $\mathscr A(m, F)/\! \sim\, =\left\{[S] ~|~ S\in \mathscr I(\left\langle m,m+1\right\rangle, F)\right\}$
where $[S]$ denotes the equivalence class of $S$ with respect to $\sim$. 
 As a consequence of this result, in order to determine explicitly the elements in the set $\mathscr A(m, F)$ we need
\begin{itemize}
\item[1)] an algorithm to compute the set $\mathscr I(\left\langle m,m+1\right\rangle, F)$;
\item[2)] an algorithm to compute the class $[S]$, for each  $S\in\mathscr I(\left\langle m,m+1\right\rangle, F)$.
\end{itemize}

In Sections $4$ and $5$ we present these two algorithms. In both cases the fundamental idea will be to order the elements of $\mathscr I(\left\langle m,m+1\right\rangle, F)$ and  $[S]$  in a rooted  tree and characterize the sons of  an arbitrary vertex in this tree.

If $S$ is a numerical semigroup such that $S=\left\langle \mathcal X\right\rangle$ then we say that $\mathcal X$ is a system of generators of $S$. Moreover, if $S\neq \left\langle \mathcal X'\right\rangle$ for all $\mathcal X' \varsubsetneq \mathcal X$, then  we say that $\mathcal X$ is a minimal system of generators of $S$. In \cite[Corollary 2.8]{libro} is shown that
$S$ has a unique minimal system of generators, which in addition is finite.  We denote by $\mgs (S)$  the minimal system of generators of $S$ and $\e(S)=\card(\mgs (S))$ is called the embedding dimension of $S$.

In \cite{wilf} Wilf conjectured that if $S$ is a numerical semigroup  then $\e(S) \g(S)\leq (\e(S)-1) (\F(S)+1)$. This question is still widely open and it is  one of the most important problems in numerical semigroups theory. A very good source of the state of the art of this problem  is  \cite{delgado}. Finally, in the last section,  we prove Wilf's conjecture for almost-positioned numerical semigroups.


\section{Elementary almost-positioned  numerical semigroup}\label{S2}

Note that $\N$ is an AP-semigroup and $\F(\N)=-1$. If $S$ is a numerical semigroup with $S\neq \N$ then $\F(S)\in\N\backslash \{0\}$.
\begin{lemma}\label{1}
If  $S$ is  an AP-semigroup then $\m(S)+1\in S$.
\end{lemma}
\begin{proof}
Follows trivially for $S=\N$. Suppose that $S\neq \N$. Since $\F(S)\in\N\backslash S$ we have that $\F(S)+\m(S)+1-\F(S)\in S$. Hence $\m(S)+1\in S$.
\end{proof}

It is straightforward to prove our next result.

\begin{proposition}\label{2}~
\begin{enumerate}
\item $\N$ is the only AP-semigroup with multiplicity equal to $1$. 
\item $\left\{0,2,\rightarrow\right\}$ is the only AP-semigroup with multiplicity $2$.
\item If $S$ is a numerical semigroup  with $\F(S)=\m(S)-1$  then  $S=\left\{0,\m(S),\rightarrow\right\}$  is an AP-semigroup.
\item If $S$ is a numerical semigroup  such that $\m(S)+1\in S$ and  $\F(S)=\m(S)+2$ then  $S=\left\{0,\m(S),\rightarrow\right\}\setminus \{F(S)\}$ and thus $S$ is  an AP-semigroup.
\end{enumerate}
\end{proposition}

Now we will determine the whole set of AP-semigroup  $S$ with $\m(S)\geq 4$ and $\m(S)+3\leq \F(S)\leq 2\m(S)-1$.  By using \cite[Proposition 2.1]{zhao} we deduce the following result.

\begin{lemma}\label{3}
 Let $m$ be an integer such that $m\geq 4$, $F\in\left\{m+3,\ldots,2m-1\right\}$ and let $A\subseteq \left\{m+1,\ldots,F-1\right\}$. Then $S=\left\{0,m\right\}\cup A\cup \left\{F+1,\rightarrow\right\}$ is an elementary numerical semigroup with multiplicity $m$ and Frobenius number $F$. Moreover, every elementary numerical semigroup   with multiplicity $m$ and Frobenius number $F$ is of this form.
\end{lemma}

Recall (by Lemma \ref{1}) that  if $S$ is an  AP-semigroup  then $\m(S)+1\in S$ and thus we have the following.

\begin{proposition}\label{4}
 Let $m$ be an integer such that $m\geq 4$, $F\in\left\{m+3,\ldots,2m-1\right\}$ and let $A\subseteq \left\{m+2,\ldots,F-1\right\}$. Then $S_{A}=\left\{0,m, m+1\right\}\cup A\cup \left\{F+1,\rightarrow\right\}$ is an elementary  AP-semigroup  if and only if  for all $x\in \left\{m+2,\ldots, F-1\right\}\backslash A$, we have that $\F+m+1-x\in A$.
\end{proposition}

\begin{proof}
$Necessity$. Clearly, $S_{A}$ is a  numerical semigroup with $\m(S_{A})=m$ and $\F(S_{A})=F$. If $x\in \left\{m+2,\ldots, F-1\right\}\backslash A$ then $x\in \N\backslash S_{A}$, and as $S_{A}$ is AP-semigroup, we get that  $\F+m+1-x\in S_{A}\cap \left\{m+2,\ldots, F-1\right\}$ which ensures that $\F+m+1-x\in A$.

$Sufficiency$.  By applying Lemma \ref{3}, we have that  $S_{A}$ is an elementary numerical semigroup with $\m(S_{A})=m$ and $\F(S_{A})=F$. If  $x\in \N\backslash S_{A}$ then  either $x\in \left\{1,\ldots, m-1\right\}$ or $x\in \left\{m+2,\ldots,F-1\right\}\backslash A$. In both cases $\F+m+1-x\in S_{A}$. Hence  $S_{A}$ is an AP-semigroup.
\end{proof}

Given $q\in \Q$ we denote by $\lfloor q\rfloor=\max \left\{z\in \Z ~|~ z\leq q\right\}$ and
$\lceil q \rceil=\min \left\{z\in \Z ~|~ z\geq q\right\}$.

\begin{lemma}\label{5}
 Let $m$ be an integer with $m\geq 4$, $F\in\left\{m+3,\ldots,2m-1\right\}$ and $A\subseteq \left\{m+2,\ldots,F-1\right\}$ such that  $S_{A}$ is an AP-semigroup. Then $\lceil \frac{F-m-2}{2} \rceil\leq \card (A)$. 
\end{lemma}

\begin{proof}
Let $B=\left\{m+2,\ldots, F-1\right\}\backslash A$. Then  $\left\{m+2,\ldots, F-1\right\}=A \sqcup B$, where $\sqcup $ means  disjoint union. Therefore $F-m-2= \card (A)+ \card (B)$. By Proposition \ref{4}, the map 
\[B \rightarrow A, ~  b  \mapsto F+m+1-b\]
is injective and so  $\card (B)\leq \card (A)$. It follows that $F-m-2\leq 2. \card (A)$ and thus  $\lceil \frac{F-m-2}{2} \rceil\leq \card (A)$. 
\end{proof}

The following  algorithm compute  the set of all elementary AP-semigroups with a given multiplicity and Frobenius number.

\begin{algorithm}\label{6}\mbox{}\par
\textsc{Input}: $m$ and $F$  nonnegative integers such that $m\geq 4$, $F\in\left\{m+3,\ldots,2m-1\right\}$.\par
\textsc{Output}:  The set $\left\{S ~|~ S ~\text{is an AP-semigroup}, \m(S)=m ~ \text{and}~\F(S)=F   \right\}$.
\begin{enumerate}
\item  $\mathcal{B}=\big\{A\subseteq \left\{m+2,\ldots,F-1\right\}~|~\card (A) \geq \frac{F-m-2}{2}\big\}$.
\item  $\mathcal{C}=\big\{A\in\mathcal{B} ~|~ F+m+1-x\in A ~ \text{for all} ~x\in \left\{m+2,\ldots,F-1\right\}\setminus A\big\}$.
\item Return $\left\{S_{A} ~|~ A\in \mathcal{C}\right\}$.
\end{enumerate}
\end{algorithm}

\begin{example}\label{7}
Using the previous algorithm we compute the whole set  of elementary AP-semigroups  with multiplicity $6$ and Frobenius number $10$.
\begin{enumerate}
\item  the first loop constructs \\ $\mathcal{B}=\big\{A\subseteq \left\{8,9\right\}~|~\card (A)\geq 1\big\}$=$\big\{\left\{8\right\},\left\{9\right\},\left\{8,9\right\}\big\}$.
\item the second loop constructs  $\mathcal{C}=\big\{\left\{8\right\},\left\{9\right\},\left\{8,9\right\}\big\}$. 
\item return $\big\{S_{\{8\}}, S_{\{9\}}, S_{\{8,9\}}\big\}=$\\
 $\big\{\left\{0,6,7,8,11,\rightarrow\right\},\left\{0,6,7,9,11,\rightarrow\right\},\left\{0,6,7,8,9,11,\rightarrow\right\}\big\}$.
\end{enumerate}
\end{example}


\section{Non-elementary almost-positioned numerical semigroups}\label{S3}

Unless otherwise stated, throughout this section $m$ and $F$ are two positive integers  such that $m\geq 2$, $F>2m$ and $F\not\in \langle m, m+1\rangle$. 

Since the set of irreducible numerical semigroups play an important role in the study of the set $\mathscr A(m, F)$, we need the next results (see for instance \cite[Lemma 4]{computer}).

\begin{lemma}\label{8}
Let S be a numerical semigroup. Then $S$  is irreducible if and only if $\left\{x\in\N\backslash S ~|~\F(S)-x\not\in S ~ \text{and} ~x\neq \frac{\F(S)}{2} \right\}=\emptyset$.
\end{lemma}

\begin{lemma}\label{9}
If $S$ is a non  irreducible numerical semigroup  and $\alpha (S) =\max \left\{x\in\N\backslash S ~|~\F(S)-x\not\in S \text{and} ~x\neq \frac{\F(S)}{2} \right\}$, then $S\cup \{\alpha (S)\}$ is an irreducible numerical semigroup with Frobenius number $F(S)$.
\end{lemma}

\begin{proposition}\label{10}
If $S$ is an  irreducible numerical semigroup and $\m(S)+1\in S$, then $S$ is an  AP-semigroup.
\end{proposition}

\begin{proof}
If $x\in\N\backslash S$ and  $x\neq \frac{\F(S)}{2}$ then, by Lemma \ref{8}, we have that  $\F(S)-x\in S$.
As by hypothesis $\m(S)+1\in S$ then  $\F(S)+m(S)+1-x\in S$. If $x=\frac{\F(S)}{2}$ we claim that $\F(S)+m(S)+1-x=\frac{\F(S)}{2}+\m(S)+1\in S$.  Otherwise, using Lemma \ref{8}, we would have $\F(S)-(\frac{\F(S)}{2}+\m(S)+1)=\frac{\F(S)}{2}-(\m(S)+1)\in S$ and applying that $\m(S)+1\in S$, we obtain that $\frac{\F(S)}{2}\in S$, which is impossible.
\end{proof}

  As a consequence of Lemmas \ref{8} and \ref{9} we obtain an important result for our study.

\begin{proposition}\label{11}
Let $S$ be a numerical semigroup. Then $\bigtriangleup (S)=S\cup \left\{x\in\N\backslash S ~|~\F(S)-x\not\in S \text{and} ~x> \frac{\F(S)}{2} \right\}$ is an irreducible numerical semigroup with Frobenius  number $F(S)$.
\end{proposition}

\begin{corollary}\label{12}
Let $m$ and $F$ be integers such that $2\leq m<2m<F$ and $F\not\in \langle m, m+1\rangle$. Then there exists an AP-semigroup with multiplicity $m$ and Frobenius number $F$.
\end{corollary}
\begin{proof}
It is clear that $S= \langle m, m+1\rangle\cup \left\{F+1, \rightarrow\right\}$ is a numerical semigroup with multiplicity $m$ and Frobenius number $F$. By applying Proposition \ref{11}, we have that  
$\bigtriangleup (S)$ is an irreducible numerical semigroup with $\F(\bigtriangleup (S))=F$. Since $m<\frac{F}{2}$  we deduce that $\m(\bigtriangleup (S))=m$. 
\end{proof}

The next result uses the notation of Lemma \ref{9}.
\begin{proposition}\label{13}
Let $S$ be a non irreducible AP-semigroup such that  $\m(S)<\frac{F(S)}{2}$. Then $T=S\cup \{\alpha (S)\}$ is an AP-semigroup with $\m(T)=\m(S)$ and $\F(T)=\F(S)$.
\end{proposition}
\begin{proof}
By Lemmas \ref{9}, we deduce that $T$ is a numerical semigroup with $\m(T)=\m(S)$ and $\F(T)=\F(S)$. It still remains to see that $T$ is an AP-semigroup. As $S\subseteq T$, if $x\in\N\backslash T$ then $x\in\N\backslash S$. Since $S$ is an AP-semigroup  it implies that $\F(S)+\m(S)+1-x\in S$ and thus $\F(T)+\m(T)+1-x\in T$. Hence $T$ is an AP-semigroup.
\end{proof}

Recall that we denote by  
\[\mathscr A(m, F)=\left\{S ~|~S ~ \text{is AP-semigroup},  \m(S)=m ~\text{and} ~ \F(S)=F\right\}.\] 

By using Proposition \ref{13}, if $S\in \mathscr A(m, F)$, we  can define the following sequence of the elements in $ \mathscr A(m, F)$:

\begin{itemize}
\item $S_0=S$,
\item $S_{n+1}=\left\{ \begin{array}{ll}
  S_n\cup\{\alpha(S_n)\} & \hbox{if } S_n ~ \hbox{is non-irreducible } \\
  S_n & \hbox{otherwise}.
    \end{array}\right.$
\end{itemize}

From the definition of $\bigtriangleup (S)$ we have that following remark.

\begin{remark}\label{14}
Let $S\in \mathscr A(m, F)$ and let $(S_n)_{n\in\N}$ be the previous sequence. Then there exists a positive integer $k$ such that $S_k=\bigtriangleup (S)$.
\end{remark}

We define the following equivalence relation over $\mathscr A(m, F)$:
 \[S \sim  T  ~~ \text{if and only if} ~~ \bigtriangleup (S) =\bigtriangleup (T).\] 
 We denote the equivalence class of $S\in \mathscr{A}(m,F)$ modulo $\sim$ by $[S]=\left\{T\in \mathscr{A}(m,F) ~|~ S \sim  T \right\}$ and the quotient set  
 $\mathscr A(m, F)/\! \sim\,=\left\{[S] ~|~ S\in \mathscr A(m, F) \right\}$. 

It is easy to prove from the definitions the following result.

\begin{lemma}\label{15}
If $S\in \mathscr{A}(m,F)$ then $\bigtriangleup (S)$ is the unique irreducible numerical semigroup that contains the all elements in $[S]$.
\end{lemma}

Recall that we denote by  
\begin{multline*}
\mathscr I(\left\langle m,m+1\right\rangle, F):=\left\{S~|~ S ~ \text{ is irreducible numerical semigroup},  \right.\\ \left. \m(S)=m, \F(S)=F \text{and}~ \m(S)+1\in S \right\}.
 \end{multline*}
As a consequence of Proposition \ref{10} and Lemma \ref{15} we have the following result.

\begin{proposition}\label{16}
  The quotient set $\mathscr A(m, F)/\! \sim=\left\{[S] ~|~ S\in \mathscr I(\left\langle m,m+1\right\rangle, F) \right\}$. Moreover, if $\{S, T\}\subseteq \mathscr I(\left\langle m,m+1\right\rangle,F)$ and $S\neq T$ then $[S]\cap[T]=\emptyset$.
\end{proposition}

In view of Proposition \ref{16}, in order to determine explicitly the elements in the set $\mathscr A(m,F)$ we need:
\begin{itemize}
\item[1)] an algorithm to compute the set $\mathscr I(\left\langle m,m+1\right\rangle,F)$;
\item[2)] an algorithm to compute the class $[S]$, for each  $S\in \mathscr I(\left\langle m,m+1\right\rangle,F)$.
\end{itemize}

Our goal in the next sections will be to give algorithms to solve $1)$ and $2)$.


\section{Algorithm to compute the set $\mathscr I(m, m+1,F)$}\label{S4}

Unless otherwise stated, throughout this section $m$ and $F$ are two positive integers  such that $m\geq 2$, $F>2m$ and $F\not\in \langle m, m+1\rangle$. We denote by

\[\mathcal C (\langle m, m+1\rangle, F)= \bigtriangleup\big(\langle m, m+1\rangle\cup \{F+1,\rightarrow\}\big).\]

 Note that from the proof of  Corollary \ref{12}, we have that  $\mathcal C (\langle m, m+1\rangle, F)\in \mathscr I(\left\langle m,m+1\right\rangle,F)$.

\begin{proposition}\label{17}
$\mathcal C (\langle m, m+1\rangle, F)$ is the unique element in  $\big\{S\in \mathscr I(\langle m, m+1\rangle, F) ~|~ \left\{x\in \msg (S) ~|~x<\frac{F}{2}\right\}=\{m,m+1\}\big\}$.
\end{proposition}
\begin{proof}
First we have that $\mathcal C (\langle m, m+1\rangle, F)\in \mathscr I(\langle m, m+1\rangle, F)$. If $x\in \mathcal C (\langle m, m+1\rangle, F)$ and $x<\frac{F}{2}$, then $x\in\langle m, m+1\rangle$. This proves that $\left\{x\in \msg (\mathcal C (\langle m, m+1\rangle, F)) ~|~x<\frac{F}{2}\right\}=\{m,m+1\}$.

Conversely, assume that $S\in \mathscr I(\langle m, m+1\rangle, F)$ and $\left\{x\in \msg (S) ~|~x<\frac{F}{2}\right\}=\{m,m+1\}$. By applying  Lemma \ref{8}, we obtain that $S=\bigtriangleup\big(\langle m, m+1\rangle\cup \{F+1,\rightarrow\}\big)$ and thus $S=\mathcal C (\langle m, m+1\rangle, F)$.
\end{proof}

Note that as a consequence of Proposition \ref{17}, we deduce that if  $S\in \mathscr I(\langle m, m+1\rangle, F)\backslash \left\{\mathcal C (\langle m, m+1\rangle, F)\right\}$ then there exists a positive integer
$\beta (S)=\min \left\{x\in \msg (S)\backslash \{m,m+1\} ~|~x<\frac{F}{2}\right\}$.

We need to introduce some useful results to compute all elements in the set $\mathscr I(\langle m, m+1\rangle, F)$.

\begin{lemma}\cite[Corollary 4]{posicionados}\label{18}
A numerical semigroup S is irreducible if and only if $\lceil \frac{\F(S)+1}{2} \rceil=\g(S)$.
\end{lemma}

\begin{lemma}\cite[Lemma 1.7]{colloquium}\label{19}
Let $S$ be a numerical semigroup and $x\in S$. Then $S\backslash \{x\}$ is a numerical semigroup if and only if $x\in  \msg (S)$.
\end{lemma}

\begin{proposition}\label{20}
If $S\in \mathscr I\big(\langle m, m+1\rangle,F\big)\backslash \left\{\mathcal C (\langle m, m+1\rangle, F)\right\}$,  then 
$T=\left(S\backslash \{\beta (S)\}\right)\cup \left\{F-\beta (S)\right\}\in \mathscr I\big(\langle m, m+1\rangle,F\big)$. 
\end{proposition}
\begin{proof}
By Lemma \ref {19}, we get that $S\backslash \{\beta (S)\}$ is a numerical semigroup. Since $\beta (S)<\frac{F}{2}$, then $F-\beta (S)>\frac{F}{2}$ and so $2(F-\beta (S))\in T$. Hence,  to prove that $T$ is a numerical semigroup it suffices to show that $F-\beta (S)+s\in S$ for all $s\in S \backslash \{0,\beta (S)\}$. 
From Lemma \ref {8},  $F-\beta (S)+s\not\in S$, implies that either  $F-(F-\beta (S)+s)\in S$  or $(F-\beta (S)+s)=\frac{F}{2}$. If $\beta (S)-s\in S$, then $\beta (S)\not\in \msg(S)$, which is impossible. If $(F-\beta (S)+s)=\frac{F}{2}$, then $\beta (S)=\frac{F}{2}+s> \frac{F}{2}$, a contradiction again.
Moreover, as $\g(S)=\g (T)$ then, by Lemma \ref{18}, we obtain that $T$ is an irreducible numerical semigroup.
\end{proof}

From Proposition \ref{20}, we can define recurrently the following sequence of elements of  $\mathscr I\big(\langle m, m+1\rangle,F\big)$:

\begin{itemize}
\item $S_0=S$,
\item $S_{n+1}=\left\{ \begin{array}{ll}
 \left(S\backslash \{\beta (S_n)\}\right)\cup \left\{F-\beta (S_n)\right\} & \hbox{if } S_n\neq \mathcal C (\langle m, m+1\rangle, F)\\
  \mathcal C (\langle m, m+1\rangle, F) & \hbox{otherwise}.
    \end{array}\right.$
\end{itemize}
 
As a consequence of Proposition \ref{17}, we have the following remark.
\begin{remark}\label{21}
If $S\in \mathscr I\big(\langle m, m+1\rangle,F\big)$ and $(S_n)_{n\in \N}$ is  the previous sequence, then  there exists a nonnegative integer $k$ such that $S_k= \mathcal C (\langle m, m+1\rangle, F)$.
\end{remark}

A graph $G$ is a pair $(V ,E)$, where $V$ is a nonempty set  and $E$ is a subset of $\left\{(v,w)\in V\times V ~|~ v\neq w\right\}$.  The elements of $V$ and  $E$ are called  vertices and edges of $G$, respectively. A path of length $n$ connecting the vertices $u$ and $v$ of $G$ is a sequence of distinct edges of the form $(v_0,v_1)$, $(v_1,v_2)$,$\ldots$, $(v_{n-1},v_n)$ with $v_0 = u$ and $v_n = v$.

A graph $G$ is a tree if there exists a vertex $r$ (known as the root of $G$) such that for every other vertex $v$ of $G$, there exists a unique path connecting $v$ and $r$. If $(u,v)$ is an edge of the tree then we say that $u$ is a son of $v$.

We define the graph $G\big( \mathscr I(\langle m, m+1\rangle,F)\big)$ as follows: $\mathscr I(\langle m, m+1\rangle,F)$ is the set of vertices
 and  $(S,T)\in \mathscr I(\langle m, m+1\rangle,F)\times \mathscr I(\langle m, m+1\rangle,F)$ is an edge if $T=\left(S\backslash \{\beta (S)\}\right)\cup \left\{F-\beta (S)\right\}$. 

As a consequence of Proposition \ref{21} we have the following result.

\begin{theorem}\label{22}
The graph  $G\big( \mathscr I(\langle m, m+1\rangle,F)\big)$ is a tree rooted in $\mathcal C (\langle m, m+1\rangle, F)$. 
\end{theorem}

Observe that the tree $G\big( \mathscr I(\langle m, m+1\rangle,F)\big)$ can be constructed recursively, starting in $\mathcal C (\langle m, m+1\rangle, F)$, in each step we are joining each of the vertices with its sons.  Our next goal is to characterize the sons of an arbitrary vertex in the tree $G\big( \mathscr I(\langle m, m+1\rangle,F)\big)$.

\begin{lemma}\cite[Proposition 2.5]{forum}\label{23}
Let $S$ be an irreducible numerical semigroup  with $\F(S)=F$, ~ $x\in  \msg (S)$, ~ $x<F$, ~ $2x-F\not\in S$, ~ $3x\neq 2F$ and $4x\neq 3 F$. Then $S\backslash \{x\}\cup \{F-x\}$ is irreducible numerical semigroup with Frobenius number $F$.
\end{lemma}

Observe that from Proposition \ref {17}, we have that $\left\{x\in  \msg \big(\mathcal C (\langle m, m+1\rangle, F)\big)\backslash \{m,m+1\} ~|~ x<\frac{F}{2}\right\}=\emptyset$ and so the  element  $\beta \big(\mathcal C (\langle m, m+1\rangle, F)\big)$ does not exist.
By convention we say that $\beta \big(\mathcal C (\langle m, m+1\rangle, F)\big)=+\infty$.

\begin{proposition}\label{24}
In the tree $G\big( \mathscr I(\langle m, m+1\rangle,F)\big)$ if $S\in \mathscr I(\langle m, m+1\rangle,F)$, then  the set of sons of vertex $S$ are  $S\backslash \{x\}\cup \{F-x\}$ verifying:
\begin{enumerate}
\item  $x\in msg(S)$ and $\frac{F}{2}<x<F$,
\item  $2x-F\not\in S$, $3x\neq 2F$ and $4x\neq 3F$,
\item  $m+1< F-x < \beta (S)$.
\end{enumerate}
\end{proposition}
\begin{proof}
Suppose that $x\in \msg(S)$ fulfilling the conditions $1)$, $2)$ and $3)$. By applying Lemma \ref {23},  we obtain that  $T=(S\backslash \{x\})\cup \{F-x\}\in \mathscr I(\langle m, m+1\rangle,F)$. Furthermore,  by condition 3) we have that $\beta (T)= F-x$. Hence, $S=\left(T\backslash \{\beta (T)\}\right)\cup \left\{F-\beta (T)\right\}$ and consequently $T$ is a son  of $S$.

Conversely, if $T$ is a son of $S$,  then $S=\left(T\backslash \{\beta (T)\}\right)\cup \left\{F-\beta (T)\right\}$. Thus $T= \left(S\backslash \{F- \beta (T)\}\right)\cup \left\{F-(F-\beta (T))\right\}$. It is clear that $F-\beta (T)\in \msg(S)$, $\frac{F}{2}< F-\beta (T)< F$, $F-(F-\beta (T))< \beta (S)$ and $F-\beta (T)> m+1$.
Finally, if we suppose that $2(F-\beta (T))-F\in S$, or $3(F-\beta (T))= 2F$, or $4(F-\beta (T))= 3F$, in all these cases we obtain that $F\in S$, which leads us to a contradiction.
\end{proof}

Now we are ready to  show how to build, iteratively, all the elements in $ \mathscr I(\langle m, m+1\rangle,F)$. 
Note that $( \mathscr I(\langle m, m+1\rangle,F)$ is a finite set.  In fact if $S\in \mathscr I(\langle m, m+1\rangle,F)$ we deduce that $\langle m, m+1\rangle\cup \{F+1, \rightarrow \}\subseteq S$ and there are finitely many numerical semigroups  that contain 
$\langle m, m+1\rangle\cup \{F+1, \rightarrow \}$.

\begin{algorithm}\label{25}\mbox{}\par
\textsc{Input:}  $m$ and $F$ positive integers such that $m< \frac{F}{2}$ and $F\not\in \langle m, m+1\rangle$ .\par
\textsc{Output:} The set $\mathscr I(\langle m, m+1\rangle,F)$.
\begin{itemize}
\item[1.]  $X=\left\{\mathcal C (\langle m, m+1\rangle,F)\right\}$, ~ $Y=\left\{\mathcal C (\langle m, m+1\rangle,F)\right\}$.
\item[2.] For each $S\in Y$  computes $Y_S=\left\{T~|~T=S\backslash \{x\}\cup \{F-x\} ~\text{ fulfilling the conditions of Proposition}~\ref{24} \right\}$. 
\item[3.] $Y=\bigcup_{S\in Y} Y_S$.
\item[4.] If $Y=\emptyset$ then return $X$.
\item[5.] $X=X\cup Y$  and go to step $2$.
\end{itemize}
\end{algorithm}

\begin{example}\label{26}
 Let us compute compute the whole set $( \mathscr I(\langle 10, 11\rangle,59)$. We start by the root of the tree, $\mathcal C (\langle 10, 11\rangle, 59)=\bigtriangleup\big(\langle 10, 11\rangle\cup \{60,\rightarrow\}\big)$. \\
We have that $\langle 10, 11\rangle\cup \{60,\rightarrow\}=\langle 10,11,67,68,69\rangle$ and thus $\bigtriangleup\big(\langle 10,11,67,68,69\rangle\big)=\langle 10,11,34,35,36\rangle$.

Now using Algorithm \ref{25} we obtain the following:
\begin{enumerate}
\item  $X=\left\{\langle 10,11,34,35,36\rangle\right\}$ and  $Y=\left\{\langle 10,11,34,35,36\rangle\right\}$
\item first loop computes $Y_{\langle 10,11,34,35,36\rangle}=\langle 10,11,25\rangle$ and so $Y=\langle 10,11,25\rangle$
\item second loop computes $Y_{\langle 10,11,25\rangle}=\emptyset$ and so $Y=\langle 10,11,25\rangle$
\item return $( \mathscr I(\langle 10, 11\rangle,59)=\left\{\langle 10,11,34,35,36\rangle, \langle 10,11,25\rangle\right\}$.
\end{enumerate}
\end{example}


\section{Algorithm to compute the class $[\triangle]$}\label{S4}

Unless otherwise stated, throughout this section $m$ and $F$ are two positive integers  such that $m\geq 2$, $F>2m$ and $F\not\in \langle m, m+1\rangle$.  Let $\triangle$ be numerical semigroup  in $\mathscr I(\langle m, m+1\rangle,F)$. Our aim, in this section, is to give an algorithm method that compute the class $[\triangle]=\left\{T\in \mathscr{A}(m,F) ~|~ T \sim  \triangle \right\}$.

We define the graph $G\big([\triangle] \big)$ as follows:  $[\triangle]$ is the set of vertices 
 and  $(S,T)\in [\triangle]\times [\triangle]$ is an edge if $T=S\cup \left\{\alpha (S) \right\}$. 

As a consequence  of the sequence, defined before Proposition \ref{14}, $(S_n)_{n\in\N}$ we have the following result.

\begin{theorem}\label{27}
If $\triangle\in \mathscr I(\langle m, m+1\rangle,F)$, then $G\big([\triangle] \big)$   is a tree rooted in $\triangle$.
\end{theorem}

We know that if $S$ is a son of $T$ in $G\big([\triangle] \big)$  then $S\cup \{\alpha (S)\}=T$. Therefore $S=T\backslash \{\alpha (S)\}$  and $T\backslash \{\alpha (S)\}\in \mathscr A(m, F)$. Moreover, by Lemma \ref{19}, we have that $\alpha (S)\in \msg(T)$.

\begin{lemma}\label{28}
Let $T\in \mathscr A(m, F)$ and $x\in \msg(T)\backslash \{m,m+1\}$ with $x< F$. Then $T\backslash \{x\}\in \mathscr A(m, F)$ if and only if $F+m+1-x\in T\backslash \{x\}$.
\end{lemma}

\begin{proof}
$Necessity$. Since $x\not\in T\backslash \{x\}$ and $T\backslash \{x\}\in \mathscr A(m, F)$ then, by definition, $F+m+1-x\in  T\backslash \{x\}$.

$Sufficiency$. If $x\in \msg(T)\backslash \{m,m+1\}$ then   $T\backslash \{x\}$ is a numerical semigroup with $\m(T\backslash \{x\})=m$ and $\F(T\backslash \{x\})=F$. We need to prove that $T\backslash \{x\}$ is an AP-semigroup, that is, if $h\in \N\backslash \left(T\backslash \{x\}\right)$ then $F+m+1-h\in T\backslash \{x\}$. We distinguish two cases.

If $h=x$ the result is trivial. If $h\neq x$ we have that $h\not\in T$ and thus $F+m+1-h\in T$, because $T\in \mathscr A(m, F)$. Now, if $F+m+1-h=x$ we obtain that $h=F+m+1-x\in T\backslash \{x\}$, yielding a contradiction. Therefore $F+m+1-h\in T\backslash \{x\}$ and thus $T\backslash \{x\}\in \mathscr A(m, F)$.
\end{proof}

The next result characterizes the sons of a vertex $T$ in the tree $G\big([\triangle]\big)$. We distinguish two cases depending on whether $T=\triangle$ or $T\neq \triangle$.

\begin{proposition}\label{29}
Let $\triangle\in \mathscr I(\langle m, m+1\rangle,F)$ and $T\in [\triangle]$.
Then the sons of $T$ in $G\big([\triangle]\big)$  are:
\begin{enumerate}
\item $\big\{\triangle\backslash \{x\}~|~ x\in\msg(\triangle)\backslash \{m,m+1\},  ~ \frac{F}{2}<x<F, ~x\neq\frac{F}{2}+m+1 ~\text{and}~ F+m+1\neq 2x \big\}$ if $T=\triangle$.
\item  $\big\{T\backslash \{x\}~|~ x\in\msg(T)\backslash \{m,m+1\},  ~ \alpha(T)<x<F ~ \text{and}~ F+m+1-x\in T\backslash \{x\} \big\}$ if $T\neq\triangle$.
\end{enumerate}
\end{proposition}
\begin{proof}
\begin{enumerate}
\item If $S$ is a son of $\bigtriangleup$, then $S\in \mathscr A(m, F)$ and $\triangle=S\cup\{\alpha (S)\}$. Hence $S=\triangle\backslash\{\alpha (S)\}$, $\alpha (S)\in\msg(\triangle)\backslash \{m,m+1\}$, $\frac{F}{2}<\alpha(S)<F$ and $F+m+1-\alpha(S)\in \triangle\backslash \{\alpha(S)\}$.  Thus, we obtain that  $F+m+1\neq 2\alpha(S)$. Furthermore $\frac{F}{2}+m+1\neq \alpha(S)$, because otherwise we would have $F+m+1-\alpha(S)=F+m+1-\frac{F}{2}-m-1=\frac{F}{2}\in \triangle\backslash\{\alpha (S)\}$, a contradiction.

Conversely, suppose that $ x\in\msg(\triangle)\backslash \{m,m+1\}$,   $\frac{F}{2}<x<F$, $x\neq\frac{F}{2}+m+1$ and $F+m+1\neq 2x$. Let us see that $F+m+1-x\in \triangle\backslash \{x\}$. Since $x\in \msg(\triangle)$ and $x\neq m+1\in \triangle$ then we have that $x-(m+1)\not\in \triangle$. By applying, Lemma \ref{8}, we get that $F-(x-(m+1))\in \triangle$ or 
$x-(m+1)=\frac{F}{2}$. Hence  $F+m+1-x\in \triangle$. On the other hand as $F+m+1\neq 2x$ then $F+m+1-x\in \triangle\backslash\{x\}$. By Lemma \ref{28}, we have that $\triangle\backslash\{x\}\in \mathscr A(m, F)$.  As $\triangle$ is irreducible, by using Lemma \ref {8}, we get that $\alpha (\triangle\backslash\{x\})= x$. Therefore $\triangle= (\triangle\backslash\{x\})\cup \left\{\alpha(\triangle\backslash\{x\})\right\}$ and so $\triangle\backslash\{x\}$ is a son of $\triangle$.

\item  If $S$ is a son of $T$, then $S\in \mathscr A(m, F)$ and $T=S\cup\{\alpha (S)\}$. Therefore $S=T\backslash\{\alpha (S)\}$ and clearly $\alpha (S)\in\msg(T)\backslash \{m,m+1\}$  and $\alpha(S)< F$.  By Lemma \ref{28}, it follows that $F+m+1-\alpha(S)\in T\backslash\{\alpha(S)\}$. Moreover  $\alpha(T)<\alpha(S)$.

Conversely, if $ x\in\msg(T)\backslash \{m,m+1\}$,   $\alpha(T)<x<F$ and $F+m+1-x\in T\backslash\{x\}$, then by Lemma \ref{28} $T\backslash\{x\}\in \mathscr A(m, F)$. Also it is clearly  $\alpha(T\backslash\{x\})=x$. In such way we have that $T=T\backslash\{x\}\cup \{\alpha(T\backslash\{x\})\}$ and thus $T\backslash\{x\}$ is a son of $T$.
\end{enumerate}
\end{proof}

We can already present the algorithm announced at the beginning of this section.

\begin{algorithm}\label{30}\mbox{}\par
\textsc{Input:}  $m$ and $F$ positive integers such that $2\leq m< 2m < F$, $F\not\in \langle m, m+1\rangle$ and $\triangle\in \mathscr I(\langle m, m+1\rangle, F)$  .\par
\textsc{Output:} The class $[\triangle]$.
\begin{itemize}
\item[1.]  $[\triangle]=\{\triangle\}$ and $B=\{\triangle\}$.
\item[2.] For each $S\in B$  compute $H_S=\left\{T ~| ~ T~ \text{is a son of} ~S~ \text{in}~ G\big([\triangle]\big)\right\}$.
\item[3.] $C= \bigcup_{S\in B} H_S$.
\item[4.] If $C=\emptyset$ then return $[\triangle]$.
\item[5.] $[\triangle]=[\triangle]\cup C$, $B=C$  and go to step $2$.
\end{itemize}
\end{algorithm}

\begin{example}\label{31}
By applying  Lemma \ref{18} we obtain that $\triangle=\langle 5,6,9\rangle=\left\{0,5,6,9,10,11,12,14,\rightarrow\right\}$
$\in \mathscr I(\langle 5,6\rangle, 13)$ and $\triangle=C(\langle 5,6\rangle, 13)$. Let us compute, applying Algorithm \ref {30}, the class  $[\triangle]$.
\begin{enumerate}
\item  $[\langle 5,6,9\rangle]=\left\{\langle 5,6,9\rangle\right\}$ and  $B=\left\{\langle 5,6,9\rangle\right\}$.
\item first loop computes $H_{\langle 5,6,9\rangle}=\left\{\langle 5,6,9\rangle\backslash\{9\}=\langle5,6,14\rangle\right\}$  and $C=\left\{\langle5,6,14\rangle\right\}$.
\item then  $[\triangle]=\left\{\langle 5,6,9\rangle, \langle 5,6,14\rangle \right\}$ and  $B=\left\{\langle 5,6,14\rangle \right\}$.
\item second loop computes $H_{\langle 5,6,14\rangle}=\emptyset$ and $C=\emptyset$.
\item return  $[\triangle]=\left\{\langle 5,6,9\rangle, \langle 5,6,14\rangle \right\}$.
\end{enumerate}
\end{example}


\section{Wilf's conjecture}\label{S6}

Let $S$ be  a numerical semigroup. Denote by $N(S)=\left\{s\in S ~|~s< {\rm F}(S)\right\}$ (note that this set fully determines S).
Then $\left\{\F(S)-s ~| ~ s\in N(S)\right\}$ is a subset of $\N\backslash S$  and its  elements will be called the gaps of the first type.  
The remaining gaps of $S$, namely, $L(S)=\left\{x\in \N\backslash S ~|~ {\rm F}(S)-x\in \N\backslash S\right\}$ will call the gaps of the second type.  Let us denote by $\n(S)$ and $\l(S)$ the cardinal of $N(S)$ and $L(S)$, respectively.

 The relation between  $\n(S)$ and $\l(S)$ in a numerical semigroup is quite interesting. Wilf in  \cite{wilf} conjectured that   $\e(S)\g(S)\leq (\e(S)-1) (\F(S)+1)$. For some families of numerical semigroups this conjecture is known to be true, but the general case remains unsolved. Clearly $\g(S)=\n(S)+\l(S)$ and $\g(S)+\n(S)=\F(S)+1$  so $\l(S)\leq  \big(\e(S)-2\big)\n(S)$  is another way to present Wilf’s Conjecture.

Let $S$ be a numerical semigroup and let $n\in S\backslash\{0\}$.  The Apéry set of $S$ (named so in honour of \cite{apery})
with respect to  $n$  is $\mathrm{Ap}(S,n) := \{ s \in S ~|~ s-n \not\in S\}$. 

\begin{lemma}\cite[Lemma  1.4]{libro}\label{32}
If $S$ is a numerical semigroup and $n\in S\backslash\{0\}$ then 
\[\mathrm{Ap}(S,n) = \{ w(0), w(1), \ldots, w(n-1)\},\]
 where $w(i)$  is the least element in $S$  such that $w(i)\equiv i ~\mod n$, for all $i\in\left\{0,\ldots,n-1\right\}$.
\end{lemma}

In particular, we have that $\card(\mathrm{Ap}(S,n))=n$.

\begin{lemma}\label{33}
If $S$ is a numerical semigroup, then $\g(S)=\frac{\F(S)+1+\l(S)}{2}$.
\end{lemma}
\begin{proof}
We have that $\g(S)+\n(S)=\F(S)+1$ and $\g(S)-\l(S)=\n(S)$ and thus $\g(S)=\frac{\F(S)+1+\l(S)}{2}$.
\end{proof}

\begin{lemma}\label{34}
If $S$ is an AP-semigroup, then $\g(S)\leq\frac{\F(S)+\m(S)}{2}$.
\end{lemma}
\begin{proof}
Let $Q(S)=\left\{x\in S ~|~ 1\leq x\leq \F(S)+\m(S)\right\}$ and $\q(S)=\card(Q(S))$. Since $\left\{1,2,\ldots, \F(S)+\m(S)\right\}$ is the disjoint union of the sets $\N\backslash S$ and $Q(S)$, then $\F(S)+\m(S)=\g(S)+\q(S)$. Therefore, the map 
\[\N\backslash S \rightarrow  Q(S), ~  x  \mapsto \F(S)+\m(S)+1-x \]
is injective and thus $\g(S)\leq \q(S)$. Hence, $2\g(S)\leq \g(S)+\q(S)=\F(S)+\m(S)$, obtaining the desired result.
\end{proof}

As an immediate consequence of Lemmas \ref{33} and \ref{34} we have the following result.

\begin{proposition}\label{35}
If $S$ is an AP-semigroup, then $\l(S)\leq\m(S)-1$.
\end{proposition}

The next result improves the previous proposition and is the key to achieve the aim of this section.

\begin{proposition}\label{36}
Let $S$ be an AP-semigroup and let $x\in \N$. Then $x\in L(S)$ if and only if $\left\{x+\m(S)+1, \F(S)-x+\m(S)+1\right\}\subseteq \Ap(S,\m(S)+1)$.
\end{proposition}

\begin{proof}
$Necessity$. If  $x\in L(S)$ then, by definition,  $x\in \N\backslash S$ and $\F(S)-x\in \N\backslash S$. As $S$ is an AP-semigroup we obtain that  $\F(S)+\m(S)+1-x\in S$ and $\F(S)+\m(S)+1-(\F(S)-x)\in S$. Therefore, $\left\{x+\m(S)+1, \F(S)-x+\m(S)+1\right\}\subseteq  \mathrm{Ap}(S,\m(S)+1)$.

$Sufficiency$. If $\left\{x+\m(S)+1, \F(S)-x+\m(S)+1\right\}\subseteq  \mathrm{Ap}(S,\m(S)+1)$, then $x\in \N\backslash S$ and $\F(S)-x\in \N\backslash S$.  Hence $x\in L(S)$.
\end{proof}

The next result is deduced from \cite {kaplan}, \cite {Sylvester} and \cite{froberg}.

\begin{lemma}\label{37}~
\begin{enumerate}
\item If $S$ is an elementary numerical semigroup  then $S$ verifies the Wilf's Conjecture.
\item If $S$ is a numerical semigroup with $\e(S)\in\{2,3\}$ then $S$ verifies the Wilf's Conjecture.
\end{enumerate}
\end{lemma}

\begin{theorem}\label{38}
 If $S$ is an AP-semigroup  then $S$ verifies the Wilf's Conjecture.
\end{theorem}
\begin{proof} 
By applying Lemma \ref {37}, we need proofs for $\F(S)>2\m(S)$ and $\e(S)\geq 4$. Since $S$ is an AP-semigroup we have that $\m(S)+1\in S$ and so $\{2\m(S)+1,2m+2\}\subseteq S$. Consequently, we suppose that $\F(S)\geq 2\m(S)+3$. 
 If $x\in L(S)$, by Proposition \ref{36}, then  $\left\{x+\m(S)+1, \F(S)-x+\m(S)+1\right\}\subseteq \Ap(S,\m(S)+1)$.  As 
$x+\m(S)+1+\F(S)-x+\m(S)+1=\F(S)+2\m(S)+2\leq 2\F(S)$ we get that $\min\left\{x+\m(S)+1, \F(S)-x+\m(S)+1\right\}<\F(S)$.  
Therefore, we can define the map 
\[L(S) \rightarrow N(S), ~  x  \rightarrow \min\left\{x+\m(S)+1, \F(S)-x+\m(S)+1\right\}.\]

Note that  if $\{x,y\}\subseteq L(S)$ and $f(x)=f(y)$ then $x=y$ or $y=\F(S)-x$. Thus if $s\in N(S)$ then $\card\left\{x\in L(S) ~|~f(x)=s\right\}\leq 2$. Hence, we obtain that $\l(S)\leq 2.\n(S)$. By applying that $\e(S)\geq 4$ we have that $\l(S)\leq \big(\e(S)-2\big)\n(S)$. This proves that an AP-semigroup verifies Wilf's Conjecture.
\end{proof}

\bigskip

\section*{Acknowledgements}
The authors would also like to thank the referee for the constructive and helpful comments and corrections.


\end{document}